\documentclass[11pt,oneside,reqno]{amsart}
\usepackage[letterpaper,hmargin=1.065in,vmargin=0.98in,headheight=14pt,headsep=17pt]{geometry}
\usepackage[T1]{fontenc}
\usepackage{amssymb,mathpazo,microtype}

\usepackage{xcolor}
\definecolor{CrossRefBlue}{HTML}{154D9A}
\definecolor{CitationWine}{HTML}{91264F}
\definecolor{ExternalTeal}{HTML}{006D68}
\usepackage[unicode,bookmarksnumbered,colorlinks=true,
  linkcolor=CrossRefBlue,citecolor=CitationWine,urlcolor=ExternalTeal,
  pdftitle={Singular locus and annihilators in the singularity category via modules of finite length},
  pdfauthor={Souvik Dey},
  pdfsubject={Cohomology annihilators and singular loci of local rings},
  pdfkeywords={singularity category, cohomology annihilator, singular locus, cyclic modules of finite length, completion, Rouquier dimension}]{hyperref}
\usepackage[nameinlink,noabbrev]{cleveref}

\newtheorem{theorem}{Theorem}
\newtheorem{lemma}[theorem]{Lemma}
\newtheorem{proposition}[theorem]{Proposition}
\newtheorem{corollary}[theorem]{Corollary}

\theoremstyle{remark}

\newtheorem{chunk}{}[section]

\Crefname{theorem}{Theorem}{Theorems}
\Crefname{lemma}{Lemma}{Lemmas}
\Crefname{proposition}{Proposition}{Propositions}
\Crefname{corollary}{Corollary}{Corollaries}
\Crefname{appprop}{Proposition}{Propositions}
\Crefname{appendix}{Appendix}{Appendices}
\Crefname{equation}{Equation}{Equations}

\DeclareMathOperator{\fl}{fl}

\DeclareMathOperator{\ann}{ann}
\DeclareMathOperator{\ca}{ca}
\DeclareMathOperator{\CM}{CM}
\DeclareMathOperator{\Ext}{Ext}
\DeclareMathOperator{\Sing}{Sing}
\DeclareMathOperator{\Spec}{Spec}
\DeclareMathOperator{\thick}{thick}
\DeclareMathOperator{\IPD}{IPD}
\DeclareMathOperator{\pd}{pd}
\DeclareMathOperator{\Hom}{Hom} \DeclareMathOperator{\tr}{tr}
\DeclareMathOperator{\Tr}{Tr}
\newcommand{\Dsg}{\mathrm D_{\mathrm{sg}}}
\newcommand{\Db}{\mathrm D^{\mathrm b}}
\newcommand{\m}{\mathfrak m}
\newcommand{\nn}{\mathfrak n}
\newcommand{\pp}{\mathfrak p}
\newcommand{\qq}{\mathfrak q}
\newcommand{\bb}{\mathfrak b}
\newcommand{\T}{\mathcal T}
\DeclareMathOperator{\id}{id}
\newcommand{\mods}{\operatorname{mod}}
\DeclareMathOperator{\perf}{perf}
\DeclareMathOperator{\End}{End}

\DeclareMathOperator{\Supp}{Supp}

\newcommand{\E}{\mathcal E}

\newcommand{\stEnd}{\underline{\End}}

\title[Singular locus and annihilators in the singularity category]{Singular locus, annihilation of cohomology and singularity category     via modules of finite length and birational extensions}   

\author{Souvik Dey}
\address{Department of Mathematics \\ University of Arkansas \\ Fayetteville, AR 72701, U.S.A.}
\email{souvikd@uark.edu}
\urladdr{\url{https://orcid.org/0000-0001-8265-3301}} 

\subjclass[2020]{ 13D09, 13C60, 13D07, 18G80}
\keywords{Singularity category, cohomology annihilator, singular locus,
 modules of finite length, completion, Rouquier dimension, birational extension, conductor ideal}
 
\begin{document}

\begin{abstract}
Let $(R,\m,k)$ be a commutative noetherian local ring of dimension $d$.
We prove that the intersection of the annihilators of the cyclic modules of finite length
in the singularity category of $R$ has the same radical as the annihilator
of the entire singularity category and as the cohomology annihilator $\ca(R)$ of Iyengar-Takahashi. We also show that every object of the thick subcategory
generated by $k$ is a direct summand of a shift of a module of finite
length. If all cyclic modules of finite length in the singularity category can be built from a fixed
module $M$ in a uniformly bounded number of steps in the singularity
category, then we show that the singular locus of $R$ coincides with the locus where
$M$ has infinite projective dimension, and the analogous equality holds
after completion. We also show that when $R$ is reduced, the annihilator of the singularity category is contained in the conductor ideal of the integral closure of the ring, and moreover, when $d=1$ and the completion of $R$ is reduced, it follows that these two ideals coincide and in turn are also equal to $\ca^2(R)=\ca(R)$. 
\end{abstract}

\maketitle

\section{Introduction}\label{sec:intro}
  We ask to what
extent the annihilator ideal of the singularity category of a local ring  can be recovered from modules supported at the closed
point and from module-finite birational extensions. We show that cyclic modules of finite length suffice to determine
its radical, and also the cohomology annihilator of Iyengar-Takahashi. We give a generation condition under which this radical
defines the singular locus. We also show that the annihilator in singularity category of any module-finite birational extension is the conductor of that extension.  

Throughout, let $(R,\m,k)$ be a commutative noetherian local ring of dimension $d$.
Write $\mods R$ for the abelian category of finitely generated $R$-modules and
\[
  Q_R\colon \Db(\mods R)\longrightarrow
  \T :=\Dsg(R)=\Db(\mods R)/\perf(R)
\]
for the Verdier quotient by the subcategory of perfect complexes.
We write $Q$ for $Q_R$ when the ring is clear. For an object $X$ of $\T$, set
\[
  \ann_R X:=\ann_R\End_{\T}(X)=\{a\in R\mid a\id_X=0\}.
\]
The annihilator of a class of objects is the intersection of their
annihilators. Write $\fl(R)$ for the category of $R$-modules of finite
length. We compare the following  ideals.
\begin{align*}
 J_R&:=\ann_R\T, & I_R&:=\ann_R\thick_{\T}(Q_R k),\\
 B_R&:=\bigcap_{L\in\fl(R)}\ann_R\End_{\T}(Q_R L), &
 C_R&:=\bigcap_{\sqrt{\bb}=\m}\ann_R\End_{\T}\bigl(Q_R(R/\bb)\bigr).
\end{align*}
A composition series shows that $\thick_{\T}(Q_R k)$ contains the images of
all finite-length modules. Hence $J_R\subseteq I_R\subseteq B_R \subseteq C_R$.

For $j\ge1$, following \cite[Definition 2.1]{IT}, set
\[
 \ca^j(R)=\bigcap_{\substack{i\ge j\\ U,V\in\mods R}}\ann_R\Ext^i_R(U,V)
 =\bigcap_{U,V\in\mods R}\ann_R\Ext^j_R(U,V),
 \qquad
 \ca(R)=\bigcup_{j\ge1}\ca^j(R).
\]

For an ideal $\mathfrak a$, let $V_R(\mathfrak a)$ be the set of primes
containing $\mathfrak a$. Write $\Sing(R)$ for the singular locus of $R$
and $\IPD_R(M)$ for the locus where a finitely generated module $M$
has infinite projective dimension.

Iyengar and Takahashi \cite[Lemma~2.10(2)]{IT} showed that
$\Sing(R)\subseteq V_R(\ca(R))$. When $R$ is Gorenstein, Esentepe
\cite[Lemma~2.3]{zbMATH07123134} proved that $J_R=\ca(R)$
(see also \cite[5.2]{Liu}). Liu \cite[Proposition~5.3(1)]{Liu}
proved the inclusion $\ca(R)\subseteq J_R$ in general. The following
result of Liu therefore strengthens the inclusion of Iyengar and Takahashi.

\begin{theorem}(\cite[Lemma~3.10 and Corollary~4.4]{Liu})\label{liu} $\Sing(R)\subseteq V_R(J_R)$.
\end{theorem}

Kimura \cite[Theorem~2.5]{Kimura} proved that $\ca^{d+1}(R)$ and
$\ca(R)$ have the same radical. The motivation for considering $I_R$
comes from a result of Dao and Takahashi
\cite[Proposition~4.6(1)]{zbMATH06502816}. When $R$ is Cohen--Macaulay,
every singular prime contains the common annihilator of the positive
$\Ext$ groups between maximal Cohen--Macaulay modules that are locally
free on the punctured spectrum. In the singularity category, the objects
that are perfect on the punctured spectrum form precisely
$\thick_{\T}(Q_R k)$ by \cite[Corollary~4.3(3)]{Takahashi}.

Liu \cite[Proposition~5.3(2)]{Liu} proved that $\ca(R)$ and $J_R$
agree up to radical when $R$ is a localization of a finitely generated
algebra over a field or an equicharacteristic excellent local ring.
Dey, Liu, Mifune and Otake \cite[Corollary~4.13]{DLMO} established the
same equality for quasi-excellent rings of finite Krull dimension.
In the local case, our first main result \Cref{main} removes all the geometric hypotheses of Liu
\cite[Proposition~5.3(2)]{Liu}, thereby making substantial progress
toward answering the question posed in the paragraph preceding that
proposition. In fact, the common radical can be recovered from just even the images, in singularity category, of cyclic modules of finite length.
\begin{theorem}[\Cref{mainsec}, \Cref{finite}, \Cref{bounded,rqim}]\label{main}
For every commutative noetherian local ring $(R,\m,k)$ of dimension $d$,
one has $I_R=B_R$ and
\[
 \Sing(R)\subseteq V_R(\ca^{d+1}(R))=V_R(\ca(R))=V_R(J_R)=V_R(I_R)=V_R(C_R).
\]
Suppose, moreover, that there exist $M\in\mods R$ and an integer $n\ge1$
such that $Q_R(R/\bb)\in\thick_{\T}^n(Q_R M)$ for every $\m$-primary
ideal $\bb$. Then the inclusion above is an equality, and
\[
 \Sing(R)=\IPD_R(M), \qquad
 \Sing(\widehat R)=\IPD_{\widehat R}(\widehat M).
\]
Consequently, $\thick_{\T}(Q_R k)$ has finite Rouquier dimension if and
only if $\Sing(\widehat R)\subseteq\{\widehat\m\}$.
\end{theorem}

We note that Iyengar and Takahashi \cite[Theorem~4.3]{IT} proved
$\Sing(R)=V_R(\ca(R))$ under a generation hypothesis on syzygies that
is a priori stronger than finite Rouquier dimension of $\Dsg(R)$ \cite[Lemma~7.1]{IT}. Liu
\cite[Theorem~4.6]{Liu} proved $\Sing(R)=V_R(J_R)$ when $\Dsg(R)$
has finite Rouquier dimension. In \Cref{main} the uniform bound on the
number of steps is required only for the images of cyclic modules of
finite length. We impose no generation hypothesis on the rest of $\Dsg(R)$.

In another direction, the cohomology annihilator $\ca(R)$ was compared with the conductor of integral closure $\overline R$ of certain one-dimensional local Cohen--Macaulay rings in \cite{zbMATH00731838,zbMATH07123134,esentepe2025annihilationcohomologydimensionalgorenstein}. Wang showed \cite[Corollary 3.2]{zbMATH00731838}  $(R:_R \overline R)\subseteq \ca^2(R)$ for local one-dimensional  complete reduced rings $R$, and in \cite[Proposition 4.1]{Dey} the same was shown to be true under the slightly weaker hypothesis of the completion of $R$ being reduced, still assuming $\dim R=1$. Esentepe \cite[Theorem 5.10]{zbMATH07123134} showed the equality $(R:_R \overline R)=\ca(R)$ for Gorenstein  one-dimensional local rings $R$ whose completion is reduced, and later weakened the Gorenstein hypothesis to almost Gorenstein in \cite[Theorem B]{esentepe2025annihilationcohomologydimensionalgorenstein}.   Our second main result shows that the  reverse of Wang's inclusion  \cite[Corollary 3.2]{zbMATH00731838} is true generally for any commutative reduced  noetherian ring, and in fact the conductor ideal even contains the  annihilator ideal of the singularity category. 

\begin{theorem}[\Cref{cond,dim1main}]\label{intro;birat} For any commutative reduced noetherian ring $R$, one has \[\ann_R \Dsg(R)\subseteq (R:_R \overline R)\] Moreover, if $R$ is local, one-dimensional, with reduced completion, then  \[(R:_R \overline R)=\ca^2(R)=\ca(R)=\ann_R \Dsg(R)\]
\end{theorem}

Now we briefly describe the structure of the paper. After recalling the necessary terminology in \Cref{prelim}, we prove
the equality of radicals in \Cref{sec:cyclic}. For Cohen--Macaulay
rings, \Cref{cm} identifies $\ca^{d+1}(R)$ with the $\Ext$-annihilator
considered by Dao and Takahashi. In \Cref{sec:bounds} we prove a splitting
criterion for quotients of modules. Its consequences include the equality
$I_R=B_R$ and the assertions on singular locus generation in \Cref{main}.
In particular, \Cref{retract} and \Cref{retractfl} refine the thick generation descriptions of
Takahashi \cite[Theorem~4.1, Corollary~4.3(3) and Theorem~4.6]{Takahashi}. In \Cref{sec:birat} we prove \Cref{intro;birat} by relating $\ann_R \Dsg(R)$ to trace ideals and module-finite birational extensions.  

\section{Preliminaries}\label{prelim}
Throughout, $R$ will be a commutative noetherian local ring.   
We recall how to represent objects of the singularity category by
modules and how to measure the number of steps needed to build them.
We also record the facts about localization and completion used to
compare annihilators over $R$ and $\widehat R$. We will use the notations and notions introduced here throughout the remainder of the paper without possibly referencing further.

\begin{chunk} We use homological indexing
and often write $M$ for $Q_R M$ in $\T=\Dsg(R)$. By Iyengar and
Takahashi \cite[2.1, Remark~2.2 and~2.4]{ITregular}, every object of
$\T$ is isomorphic to $(Q_R M)[j]$ for some $M\in\mods R$ and
$j\in\mathbb Z$. For $M\in\mods R$ and its $i$th syzygy $\Omega_R^i M$
$(i\ge0,\ \Omega_R^0 M=M)$, we have
\[
 Q_R M=0\ \Longleftrightarrow\ \pd_R M<\infty,\qquad
 Q_R M\cong(Q_R\Omega_R^i M)[i],\qquad
 \ann_R M\subseteq A_M:=\ann_R(Q_R M).
\]
\end{chunk}

\begin{chunk}
Localization preserves perfect complexes and induces a triangle functor
$\Dsg(R)\to\Dsg(R_{\pp})$ for each $\pp\in\Spec R$. We write $X_{\pp}$
for the image of $X$ under this functor. For $M\in\mods R$, put
\[
 \IPD_R(M)=\{\pp\in\Spec R\mid \pd_{R_{\pp}}M_{\pp}=\infty\}.
\]
The equality $V_R(A_M)=\IPD_R(M)$ follows from
\cite[Propositions~3.10 and~4.2]{DLMO}. Since shifts preserve
annihilators, the preceding description of objects gives
\[
 V_R(\ann_R X)=\{\pp\in\Spec R\mid X_{\pp}\ne0\text{ in }\Dsg(R_{\pp})\}
 \qquad(X\in\T).
\]
In particular, this set is contained in
$\Sing(R)=\{\pp\in\Spec R\mid R_{\pp}\text{ is not regular}\}$,
since every regular local ring has finite global dimension.

\end{chunk}

\begin{chunk}
We follow Bondal and Van den Bergh \cite[\S\,2.2]{BVdB} and
Rouquier \cite[\S\,3.1.1]{Rouquier}. For $\mathcal U\subseteq\T$, put
\[
 \operatorname{smd}(\mathcal U)
 :=\{X\in\T\mid X\oplus X'\cong U
       \text{ for some }X'\in\T,\ U\in\mathcal U\}.
\]

For $\mathcal G\subseteq\T$ and $n\ge1$, set
\[
\begin{aligned}
 \thick_{\T}^1(\mathcal G)
 &:=\operatorname{smd}\left\{
   \bigoplus_{i=1}^r G_i[a_i]\ \middle|\
   r\ge0,\ G_i\in\mathcal G,\ a_i\in\mathbb Z\right\},\\[3pt]
 \thick_{\T}^{n+1}(\mathcal G)
 &:=\operatorname{smd}\left\{V\in\T\ \middle|\
   \begin{gathered}
   U\longrightarrow V\longrightarrow W\longrightarrow U[1] \text{ is an exact triangle }\\
   \text{for some }U\in\thick_{\T}^n(\mathcal G),\
                    W\in\thick_{\T}^1(\mathcal G)
   \end{gathered}\right\},\\[3pt]
 \thick_{\T}(\mathcal G)
 &:=\bigcup_{n\ge1}\thick_{\T}^n(\mathcal G).
\end{aligned}
\]
Here $\thick_{\T}(\mathcal G)$ is the smallest thick subcategory containing
$\mathcal G$. We write $G$ for $\{G\}$. By \cite[Lemma~2.2.1 and~(2.1)]{BVdB},
\[
 H\in\thick_{\T}^j(G)\quad\Longrightarrow\quad
 \thick_{\T}^n(H)\subseteq\thick_{\T}^{nj}(G)
 \qquad(j,n\ge1).
\]
For a thick subcategory $\mathcal S\subseteq\T$, its Rouquier dimension
\cite[Definition~3.2]{Rouquier} is
\[
 \dim\mathcal S
 :=\inf\{r\in\mathbb Z_{\ge0}\mid
          \mathcal S=\thick_{\T}^{r+1}(G)\text{ for some }G\in\mathcal S\}.
\]
Such a $G$, if it exists, is called a strong generator of $\mathcal S$. As usual, we have the convention that the inf of empty set is $\infty$.
\end{chunk}

\begin{chunk} A complex $Y\in\Db(\mods R)$ is perfect if and only if
$k\otimes_R^{\mathbf L}Y$ has bounded homology. Indeed, tensoring a
minimal free resolution of $Y$ with $k$ makes all its differentials
zero. In particular, $Q_R k=0$ if and only if $R$ is regular.

Let $\widehat R$ be the $\m$-adic completion of $R$, and write
$\widehat\m=\m\widehat R$ and $\widehat M=M\otimes_R\widehat R$.
Let $\pi\colon\Spec\widehat R\to\Spec R$ be the contraction map.
The ring $\widehat R$ is faithfully flat over $R$, is excellent of
dimension $d$, and is regular if and only if $R$ is regular
\cite[Tags~00MC, 07QW, 07NV and~07NY]{Stacks}.
We say that $R$ has an isolated singularity if
$\Sing(R)\subseteq\{\m\}$, a convention that includes regular rings.
If $\widehat R$ has an isolated singularity, then so does $R$.
Indeed, for $\pp\ne\m$ choose a prime $\qq$ lying over $\pp$.
Then $\qq\ne\widehat\m$, and regularity descends along the flat local
map $R_{\pp}\to\widehat R_{\qq}$ by \cite[Tag~00OF]{Stacks}.
\end{chunk}

\section{Equality up to radical of various annihilator ideals}\label{sec:cyclic}

In this section, we prove the equality of various ideals up to radical appearing in \Cref{main}.

We begin with some technical lemmas.

\begin{lemma}\label[lemma]{cancellation}
For $X\in\Dsg(R)$, $x\in\m$, and $f\in\End_{\Dsg(R)}(X)$,
the morphism $1_X-xf$ is invertible.
Consequently, for any distinguished triangle in $\Dsg(R)$
\[
 X\xrightarrow{x^{n+1}}X\xrightarrow{u}C\longrightarrow X[1],
 \qquad n\ge1,
\]
the equality $x^n1_C=0$ implies $x^n1_X=0$.
\end{lemma}
\begin{proof}
Let $K=K_R(x)$ be the Koszul complex with $K_1=K_0=R$,
$d_1=x1_R$, and $K_i=0$ for $i\notin\{0,1\}$. Since $K$ is a
bounded complex of finite free modules, tensoring with $K$ preserves
perfect complexes and induces an $R$-linear triangle functor
\[
 F\colon\Dsg(R)\longrightarrow\Dsg(R),\qquad
 F(Q(M))=Q(K\otimes_R^{\mathbf L}M).
\]

We first show that $x1_{F(X)}=0$. Indeed, choose $M\in \mods R$ such that $X=Q M[j]$ for some $j\in \mathbb Z$, and let $T=K\otimes_R^{\mathbf L}M[j]$. Then 
$x1_T$ is null-homotopic by \cite[Proposition 1.6.5]{zbMATH01194481}, so $x1_T=0$ in $\Db(\mods R)$. Applying $Q$ gives
\[
 x1_{F(X)}=Q(x1_T)=0.
\]

We use $x\in\m$ to show that $F$ reflects isomorphisms.
Suppose $F(Q(M))=0$. Then $K\otimes_R^{\mathbf L}M$ is perfect. Thus, $M$ is also perfect by \cite[(A.7.4), (A.7.6)]{zbMATH01544059}.
 Thus $Q(M)=0$.
If $F(g)$ is an isomorphism, then
$F(\operatorname{cone}(g))\cong\operatorname{cone}(F(g))=0$.
It follows that $\operatorname{cone}(g)=0$, so $g$ is an isomorphism.

Now $R$-linearity and the vanishing proved above give
\[
 F(1_X-xf)=1_{F(X)}-(x1_{F(X)})F(f)=1_{F(X)}.
\]
Since $F$ reflects isomorphisms, $1_X-xf$ is invertible.

Finally, suppose $x^n1_C=0$. By $R$-bilinearity of composition,
$u(x^n1_X)=x^nu=(x^n1_C)u=0$. Applying $\Hom_{\Dsg(R)}(X,-)$
to the triangle we see that $x^n1_X$ is in the kernel of the map induced by $u$, hence  $x^n1_X\in \operatorname{Im}(\Hom_{\Dsg(R)}(X,X)\xrightarrow{x^{n+1}}\Hom_{\Dsg(R)}(X,X))$, thus there exists $g\in\End_{\Dsg(R)}(X)$ with
$x^n1_X=x^{n+1}g$. Thus $(x^n1_X)(1_X-xg)=0$, and the first
assertion gives $x^n1_X=0$.
\end{proof}

\begin{lemma}\label[lemma]{detect}
Let $(S,\nn)$ be a singular commutative noetherian local ring. Then
$C_S\subseteq\bigcap_{\pp\in\Sing(S)}\pp$.
\end{lemma}

\begin{proof}
Let $a\in C_S$. 
Since $S$ is singular, so $Q(S/\nn)\neq 0$, so $a$ is not a unit. Thus, $a\in \nn$. Let $\nn\neq \pp\in \Sing(S)$, and suppose, towards a contradiction, that
$a\in C_S\setminus\pp$. 

Set $A=S/\pp$ and $e=\dim A\ge1$. Since the image of $a$ is a nonzero
nonunit in the domain $A$, we can choose $y_1,\ldots,y_{e-1}\in\nn$
such that the images of $a,y_1,\ldots,y_{e-1}$ form a system of
parameters of $A$ \cite[Tags 00KW and 00KQ]{Stacks}.
Write $\boldsymbol y=(y_1,\ldots,y_{e-1})$ and choose a prime $\qq$
minimal over $(\pp,\boldsymbol y)$. Krull's height theorem in $A$ \cite[Tag 0BBZ]{Stacks} gives
\[
 \operatorname{ht}_A(\qq/\pp)\le e-1<e=\operatorname{ht}_A(\nn/\pp),
\]
so $\qq\ne\nn$. If $a\in\qq$, then $\qq$ contains the $\nn$-primary ideal
$(\pp,\boldsymbol y,a)$, forcing $\qq=\nn$. Thus $a\notin\qq$.

Since $(\pp,\boldsymbol y,a)$ is $\nn$-primary and $\qq$ contains $(\pp, \boldsymbol{y})$, we have  $\sqrt{(\qq,a^2)}=\nn$, so the module $L=S/(\qq,a^2)$ has finite
length. As $a\notin\qq$, so $a^2\notin \qq$, and since $S/\qq$ is a domain, so we have an exact sequence
\[
 0\longrightarrow S/\qq\xrightarrow{a^2}S/\qq
 \longrightarrow L\longrightarrow0.
\]
Now $a\in C_S$ gives $a1_{Q(L)}=0$. Applying Lemma~\ref{cancellation}
with $n=1$ to the induced triangle yields $a1_{Q(S/\qq)}=0$.
Localizing at $\qq$, where $a$ is a unit, we see that $\kappa(\qq)$
is perfect over $S_\qq$. Hence $S_\qq$ is regular, and so is its
localization $S_\pp$, a contradiction.
\end{proof}

Put $S=\widehat R$ and $\nn=\m S$.  We first record the inclusion
\begin{equation}\label{extension}
 C_R S\subseteq C_S.
\end{equation}
Indeed, every $\nn$-primary ideal $\mathfrak c$ of $S$ satisfies
$\mathfrak c=(\mathfrak c\cap R)S$ and $\mathfrak c\cap R$ is $\m$-primary (because the natural map $R\to S$ induces an isomorphism $R/\m^r\cong S/\nn^r$ for every $r\ge 1$).
Flat extension of scalars preserves perfect complexes and induces an $R$-linear
triangle functor $\Dsg(R)\to\Dsg(S)$ sending $Q_R(R/(\mathfrak c\cap R))$
to $Q_S(S/\mathfrak c)$. Thus the image, in $\widehat R$, of every element of $C_R$  kills
$1_{Q_S(S/\mathfrak c)}$, proving \Cref{extension}.

\begin{theorem}\label{mainsec}
For every commutative noetherian local ring $R$ of dimension $d$ one has
\[ \Sing(R) \subseteq V_R(
 \ca^{d+1}(R))=V_R(\ca(R))=V_R(J_R)=V_R(I_R)=V_R(C_R).
\]
\end{theorem}

\begin{proof}
If $R$ is regular, then $\ca^{d+1}(R)=R$ and the claim is obvious. Suppose that $R$ is singular.
In view of \Cref{liu}, it suffices to prove
\[
 \sqrt{\ca^{d+1}(R)}=\sqrt{\ca(R)}=\sqrt{J_R}=\sqrt{I_R}=\sqrt{C_R}.
\]
We have the following chain of inclusions.
\begin{equation}\label{chain}
 \ca^{d+1}(R)\subseteq\ca(R)\subseteq J_R\subseteq I_R\subseteq C_R.
\end{equation}

The first inclusion holds by definition and the second follows from
\cite[Proposition~5.3(1)]{Liu}. The remaining inclusions follow from
$\thick_{\T}(Q_R k)$ containing the images of all modules of finite length.

It remains to show that $C_R\subseteq\sqrt{\ca^{d+1}(R)}$.
The ring $S=\widehat R$ is singular and excellent of dimension $d$.
Applying \Cref{detect} to $S$ and using \Cref{extension} and
\cite[Corollary~2.6]{Kimura}, we obtain
\begin{equation}\label{secchain}
 C_R \subseteq \bigcap_{\qq\in\Sing (S)}(\qq\cap R)
    =\sqrt{\ca^{d+1}(S)}\cap R
    \subseteq\sqrt{\ca^{d+1}(R)}.
\end{equation}
For the last inclusion of \Cref{secchain}, use $\dim S=d$ and flat base change
\[
 \Ext^i_R(U,V)\otimes_R S
    \cong \Ext^i_S(U\otimes_R S,V\otimes_R S)
 \qquad (U,V\in\mods R).
\]
If $a\in R$ annihilates the right-hand side, then
$(a\Ext_R^i(U,V))\otimes_R S=0$. Faithful flatness gives
$a\Ext_R^i(U,V)=0$, whence $\ca^{d+1}(S)\cap R\subseteq\ca^{d+1}(R)$.
Since contraction commutes with radicals, this proves \Cref{secchain}.
Together with \Cref{chain} it gives the desired equalities.
\end{proof}

Suppose now that $R$ is Cohen--Macaulay. Let $\CM(R)$ denote the
category of maximal Cohen--Macaulay $R$-modules and $\CM_0(R)$ its
full subcategory of modules that are locally free on the punctured
spectrum. For subcategories $\mathcal X,\mathcal Y$ of $\mods R$, write
\[
 \ann_R\Ext(\mathcal X,\mathcal Y)
 :=\bigcap_{\substack{i\ge1\\M\in\mathcal X,\ N\in\mathcal Y}}
     \ann_R\Ext^i_R(M,N)
\]
as in \cite[4.1]{zbMATH06502816}. We now record that the ideal considered in
\cite[Proposition~4.6(1)]{zbMATH06502816} coincides with
$\ca^{d+1}(R)$.

\begin{proposition}\label[proposition]{cm}
If $R$ is a Cohen--Macaulay local ring of dimension $d$, then
\[
 \ca^{d+1}(R)
 =\ann_R\Ext(\CM_0(R),\CM_0(R))
 =\ann_R\Ext(\CM(R),\CM(R)).
\]
\end{proposition}

\begin{proof}
Both $\CM(R)$ and $\CM_0(R)$ are closed under syzygies.
By \cite[Proposition~3.9]{zbMATH07507853} with $n=0$, and since
$\Omega_R^d U\in\CM(R)$ for every $U\in\mods R$, we have
\[
 \ann_R\Ext(\CM(R),\CM(R))
 =\ann_R\Ext(\CM(R),\mods R)
 \subseteq\ca^{d+1}(R).
\]

Conversely, every $M\in\CM_0(R)$ is a direct summand of a $d$th syzygy
by \cite[Claim~1 in the proof of Theorem~2.4]{zbMATH05796757}.
Thus,
$\ca^{d+1}(R)\subseteq\ann_R\Ext(\CM_0(R),\CM_0(R))$.

For $\mathcal X=\CM(R)$ or $\CM_0(R)$,
\cite[Proposition~3.9]{zbMATH07507853} identifies
$\ann_R\Ext(\mathcal X,\mathcal X)$ with the annihilator of the stable
category $\underline{\mathcal X}$, whose morphisms are taken modulo maps
factoring through finite free modules. The two stable annihilators agree
by \cite[Proposition~2.4(2)]{KimuraCM}, which proves the assertion.
\end{proof}

\section{Annihilation and generation in the singularity category}\label{sec:bounds}
We first use quotients of modules to describe objects with prescribed
support in $\Dsg(R)$. For support at the closed point this gives the
equality $I_R=B_R$. We then show how a uniform bound on the number of
steps needed to build the cyclic modules of finite length determines the
singular loci of $R$ and $\widehat R$.

The following observation relates annihilation to the number of steps.
For any distinguished triangle $U\to V\to W\to U[1]$ in $\T$ one has
\begin{equation}\label{product}
 (\ann_R U)(\ann_R W)\subseteq\ann_R V.
\end{equation}
Indeed, if $b$ kills $\id_W$, then $b\id_V$ factors through $U$ by exactness
of $\Hom_{\T}(V,-)$. Thus each element of $\ann_R U$ kills $b\id_V$.

Induction using \Cref{product} gives
\begin{equation}\label{levels}
 (\ann_R G)^n\subseteq\ann_R\thick_{\T}^n(G).
\end{equation}

\subsection{Direct summands and prescribed support}\label{sec:retract}

We determine when the quotient map $M\to M/\mathfrak a^tM$ has a
left inverse in the singularity category for all large $t$. This gives
a description of objects supported in an arbitrary subset of $\Spec R$
in terms of modules supported in that subset.

For \Cref{retract} we allow $R$ to be any commutative noetherian ring.
For a subset $\Phi\subseteq\Spec R$, put
\[
 \E_\Phi=\{L\in\mods R\mid\Supp_R L\subseteq\Phi\}.
\]
Following \cite{Takahashi}, let $\Dsg^\Phi(R)$ be the full subcategory
of $\T$ consisting of objects $X$ such that $X_{\pp}=0$ in
$\Dsg(R_{\pp})$ for all $\pp\notin\Phi$. Equivalently, a complex
representing $X$ is perfect at every prime outside $\Phi$.
Takahashi \cite[Theorem~4.1(3)]{Takahashi} proved that
$\Dsg^\Phi(R)=\thick_{\T}(Q_R\E_\Phi)$. The following result shows
that one step suffices.

\begin{proposition}\label[proposition]{retract}
For every finitely generated $R$-module $M$ and every ideal
$\mathfrak a$ of $R$, the following conditions are equivalent.
\begin{enumerate}
\renewcommand{\labelenumi}{\textup{(\roman{enumi})}}
\item $Q_R M\in\thick_{\T}(Q_R\E_{V_R(\mathfrak a)})$.
\item $\mathfrak a^s\id_{Q_R M}=0$ for some $s\ge1$.
\item For every sufficiently large $t$, the natural map
$Q_R M\to Q_R(M/\mathfrak a^tM)$ has a left inverse in $\T$.
\end{enumerate}
These conditions are also equivalent to $\IPD_R(M)\subseteq V_R(\mathfrak a)$.

In particular, for every subset $\Phi\subseteq\Spec R$, every object
$X$ of $\thick_{\T}(Q_R\E_\Phi)$ is a direct summand of a shift of
$Q_R L$ for some $L\in\E_\Phi$ with $\Supp_R L=V_R(\ann_R X)$.
Thus
\[
 \Dsg^\Phi(R)=\thick_{\T}(Q_R\E_\Phi)=\thick_{\T}^1(Q_R\E_\Phi).
\]
\end{proposition}

\begin{proof}
We first observe that
\begin{equation}\label{eq:retract-support}
 X\in\thick_{\T}(Q_R\E_\Phi)\quad\Longrightarrow\quad
 V_R(\ann_R X)\subseteq\Phi.
\end{equation}
Indeed, for $L\in\E_\Phi$ we have $\ann_R L\subseteq\ann_R(Q_R L)$, so
$V_R(\ann_R(Q_R L))\subseteq\Supp_R L\subseteq\Phi$.
The condition $V_R(\ann_R X)\subseteq\Phi$ is preserved under shifts,
finite direct sums and direct summands. For a triangle
$U\to V\to W\to U[1]$, \Cref{product} gives
\[
 V_R(\ann_R V)\subseteq V_R(\ann_R U)\cup V_R(\ann_R W).
\]
This proves \Cref{eq:retract-support}.

Taking $\Phi=V_R(\mathfrak a)$ in \Cref{eq:retract-support}, we see that
\textup{(i)} implies $V_R(A_M)\subseteq V_R(\mathfrak a)$, or equivalently
$\mathfrak a\subseteq\sqrt{A_M}$. Since $\mathfrak a$ is finitely generated,
this is equivalent to \textup{(ii)}. Also, $V_R(A_M)=\IPD_R(M)$ by
\cite[Propositions~3.10 and 4.2]{DLMO}, so \textup{(ii)} is equivalent
to $\IPD_R(M)\subseteq V_R(\mathfrak a)$.

Assume \textup{(ii)} and set $X=Q_R M$. If $\mathfrak a^s=0$, then
$M/\mathfrak a^tM=M$ for $t\ge s$, so \textup{(iii)} holds. Assume
$\mathfrak a^s\ne0$. We first show that for
$x\in\mathfrak a^s$ and $N\in\mods R$, every map $f\colon Q_R N\to X$
factors through the natural map $Q_R N\to Q_R(N/x^{n+1}N)$ for some
$n\ge1$. Noetherianity of $N$ gives $n$ with $(0:_N x^n)=(0:_N x^{n+1})$. Thus
multiplication by $x$ induces an isomorphism $x^nN\to x^{n+1}N$.
Composing its inverse with $x^nN\hookrightarrow N$ gives a map $g$
such that the inclusion $u\colon x^{n+1}N\hookrightarrow N$ equals $xg$.
Consequently
\[
 fQ_R(u)=(x\id_X)fQ_R(g)=0.
\]
Applying $\Hom_{\T}(-,X)$ to the triangle induced by
$0\to x^{n+1}N\xrightarrow{u}N\to N/x^{n+1}N\to0$ gives the asserted
factorization through the quotient map.

Write $\mathfrak a^s=(x_1,\ldots,x_r)$. Set $\bb_0=(0)$, $N_0=M$,
$q_0=\id_M$ and $h_0=\id_X$. We construct successive quotients
$q_i\colon M\twoheadrightarrow N_i$ and morphisms $h_i\colon Q_R N_i\to X$
in $\T$ such that $h_i Q_R(q_i)=\id_X$ for $0\le i\le r$.

Suppose $1\le i\le r$ and $N_{i-1}=M/\bb_{i-1}M$, $q_{i-1}$
and $h_{i-1}$ have been constructed. Since $N_{i-1}$ is noetherian,
choose $n_i\ge1$ such that
\[
 (0:_{N_{i-1}}x_i^{n_i})=(0:_{N_{i-1}}x_i^{n_i+1}).
\]
Put $a_i=n_i+1$ and $\bb_i=\bb_{i-1}+(x_i^{a_i})$.
Let $p_i$ be the natural projection
\[
 p_i\colon N_{i-1}\twoheadrightarrow
 N_i:=N_{i-1}/x_i^{a_i}N_{i-1}
 \cong M/\bb_iM.
\]
Since $x_i\in\mathfrak a^s$ annihilates $X$, the preceding factorization
applies with $N=N_{i-1}$, $x=x_i$ and $f=h_{i-1}$. It gives a morphism
$h_i\colon Q_RN_i\to X$ satisfying $h_i Q_R(p_i)=h_{i-1}$.
Thus $q_i=p_i\circ q_{i-1}$ is the natural quotient map and
\[
 h_i Q_R(q_i)
 =h_i Q_R(p_i)Q_R(q_{i-1})
 =h_{i-1}Q_R(q_{i-1})
 =\id_X.
\]
This completes the induction. At each step we use only that $x_i$
annihilates the fixed target $X$. No annihilation condition on
$Q_R N_{i-1}$ is required.

Taking $\bb=\bb_r=(x_1^{a_1},\ldots,x_r^{a_r})$,
$L=N_r=M/\bb M$, $q=q_r$ and $h=h_r$, we obtain
\begin{equation}\label{eq:retract}
 Q_R M\xrightarrow{Q_R(q)}Q_R L\xrightarrow{h}Q_R M,\qquad
 hQ_R(q)=\id_{Q_R M}.
\end{equation}
Put $c=1+\sum_{i=1}^r(a_i-1)$. In each monomial of degree $c$ in
$x_1,\ldots,x_r$, some $x_i$ occurs at least $a_i$ times. Thus
$\mathfrak a^{sc}=(x_1,\ldots,x_r)^c\subseteq\bb$.
For every $t\ge sc$ the map $q$ therefore factors as
$M\twoheadrightarrow M/\mathfrak a^tM\xrightarrow{\bar q_t}L$.
By \Cref{eq:retract}, $hQ_R(\bar q_t)$ is a left inverse to
$Q_R M\to Q_R(M/\mathfrak a^tM)$, proving \textup{(iii)}.

Finally, $M/\mathfrak a^tM$ belongs to $\E_{V_R(\mathfrak a)}$ for every
$t\ge1$, so \textup{(iii)} implies \textup{(i)} by closure under direct summands.

Now let $\Phi\subseteq\Spec R$ and $X\in\thick_{\T}(Q_R\E_\Phi)$.
Write $X\cong(Q_R M)[j]$ for some $M\in\mods R$ and $j\in\mathbb Z$. Then $A_M=\ann_R X$.
Taking $\mathfrak a=A_M$ in \textup{(ii)} with $s=1$, we see from
\textup{(iii)} that $Q_R M$ is a direct summand of $Q_R L$, where
$L=M/A_M^tM$ for $t\gg0$. Since $A_M^tL=0$ and $Q_R M$ is a direct
summand of $Q_R L$, we have
\[
 A_M^t\subseteq\ann_R L\subseteq \ann_R Q_R M=A_M.
\]
Hence $\Supp_R L= V_R(A_M)=V_R(\ann_R X)\subseteq\Phi$ by
\Cref{eq:retract-support}. Thus $L\in\E_\Phi$ and $X$ is a direct
summand of $(Q_R L)[j]$. This gives the asserted equality of subcategories.
\end{proof}

We return to the local ring $(R,\m,k)$. Takahashi
\cite[Corollary~4.3(3) and Theorem~4.6]{Takahashi} proves that
$\thick_{\T}(Q_R k)=\thick_{\T}^{d+1}(Q_R\fl(R))$.
The following corollary refines this.

\begin{corollary}\label[corollary]{retractfl}
Every object of $\thick_{\T}(Q_R k)$ is a direct summand
of $(Q_R L)[j]$ for some $L\in\fl(R)$ and $j\in\mathbb Z$. Thus
\[
 \thick_{\T}(Q_R k)=\thick_{\T}^{1}\bigl(Q_R\fl(R)\bigr).
\]
\end{corollary}

\begin{proof}
Take $\mathfrak a=\m$ and $\Phi=V_R(\m)=\{\m\}$ in \Cref{retract}.
Then $\E_\Phi=\fl(R)$, since a finitely generated $R$-module has finite
length if and only if its support is contained in $\{\m\}$. A composition
series for each $L\in\fl(R)$ gives $Q_R L\in\thick_{\T}(Q_R k)$.
As $k\in\fl(R)$, we get $\thick_{\T}(Q_R\fl(R))=\thick_{\T}(Q_R k)$.
The assertions follow.
\end{proof}

\begin{proposition}\label[proposition]{finite}
We have
\[
 I_R=B_R.
\]
Moreover,
\begin{align*}
 \Sing(R)&\subseteq V_R(B_R)=V_R(I_R),\\
 \Sing\widehat R&\subseteq V_{\widehat R}(B_R\widehat R)
                   =V_{\widehat R}(I_R\widehat R).
\end{align*}
\end{proposition}

\begin{proof}
By \Cref{retractfl},
\[
 I_R=\ann_R\thick_{\T}(Q_R k)
     =\ann_R\thick_{\T}^1\bigl(Q_R\fl(R)\bigr)
     =\bigcap_{L\in\fl(R)}\ann_R\End_{\T}(Q_R L)=B_R,
\]
since scalar annihilation is preserved by shifts, finite sums and
direct summands. The assertion for $R$ follows from \Cref{mainsec}.
Over $S=\widehat R$, \Cref{mainsec} and \Cref{extension} give
\[
 \Sing (S)\subseteq V_S(C_S)\subseteq V_S(C_R S)\subseteq V_S(B_R S)=V_S(I_RS).
 \qedhere
\]
\end{proof}

\subsection{The singular locus under uniform thick generation}\label{sec:bounded}
Suppose that the images of all cyclic modules of finite length belong
to $\thick_{\T}^n(Q_R M)$ for fixed $M$ and $n$. We show that $M$ and
$\widehat M$ have infinite projective dimension precisely at the
singular primes of their respective rings. We then apply this result
to the thick subcategory generated by the residue field.

\begin{corollary}\label[corollary]{bounded}
Let $M\in\mods R$ and $n\ge1$. Suppose that
\[
 Q_R(R/\bb)\in\thick_{\T}^n(Q_R M)
\]
for every $\m$-primary ideal $\bb$.

Then the singular loci of $R$ and its completion satisfy
\begin{align*}
 \Sing(R)&=\IPD_R(M)=V_R(I_R)=V_R(B_R)=V_R(J_R)=V_R(\ca^{d+1}(R)),\\
 \Sing\widehat R&=\IPD_{\widehat R}(\widehat M).
\end{align*}

\end{corollary}

\begin{proof}

By \Cref{levels} and the hypothesis,
$A_M^n\subseteq C_R$.
Since $J_R\subseteq A_M$, \Cref{mainsec} gives \mbox{$\sqrt{A_M}=\sqrt{J_R}$}.

By \cite[Propositions~3.10 and 4.2]{DLMO} and \Cref{mainsec},
\[
 \Sing(R)\subseteq V_R(J_R)=V_R(A_M)=\IPD_R(M)\subseteq\Sing(R),
\]
where the last inclusion holds because regular local rings have finite
global dimension. Together with \Cref{finite}, this proves the asserted
equalities over $R$.

For $\qq\in\Spec\widehat R$ put $\pp=\qq\cap R$.
The map $R_{\pp}\to\widehat R_{\qq}$ is faithfully flat and local. Tensoring a
minimal free resolution of $M_{\pp}$ with $\widehat R_{\qq}$ preserves exactness
and minimality, since the differential matrices still have entries in the maximal
ideal. Thus $\pd_{\widehat R_{\qq}}\widehat M_{\qq}=\pd_{R_{\pp}}M_{\pp}$ and so
\[
 \IPD_{\widehat R}(\widehat M)=\pi^{-1}(\IPD_R(M))=\pi^{-1}(\Sing(R)).
\]
Combining \Cref{finite} with $V_R(B_R)=\Sing(R)$ now gives
\[
 \IPD_{\widehat R}(\widehat M)\subseteq\Sing\widehat R
 \subseteq V_{\widehat R}(B_R\widehat R)
 =\pi^{-1}(\Sing(R))=\IPD_{\widehat R}(\widehat M).
 \qedhere
\]
\end{proof}

\begin{corollary}\label[corollary]{rqim}
    $\thick_{\Dsg(R)}(k)$ has finite Rouquier dimension if and only if $\widehat R$ has an isolated singularity.
\end{corollary}

\begin{proof}
First let $\thick_{\Dsg(R)}(k)=\thick^n_{\Dsg(R)}(M)$ for some $n\ge 1$ and $M\in \Dsg(R)$. After a shift we may assume $M\in \mods R$. As $M\in \thick^j_{\Dsg(R)}(k)$ for some $j\ge 1$, we get $\thick_{\Dsg(R)}(k)=\thick_{\Dsg(R)}^{nj}(k)$. By \Cref{bounded} we get $\Sing (\widehat R)=\IPD_{\widehat R}(k)\subseteq \{\widehat \m\}$. Conversely, if  $\widehat R$ has an isolated singularity, then so does $R$, and then by \cite[Corollary 4.5]{Takahashi} we get $\Dsg(R)=\thick_{\Dsg(R)}(k)$ which has finite Rouquier dimension by \cite[Proposition 3.13]{DLT} and \cite[Lemma 7.1]{IT}.  
\end{proof}

For a  result related to \Cref{rqim} giving part of one implication, we refer the reader to \cite[Corollary 4.10]{mifune2026stronggenerationsubcategoriesmodule}, however, our approach was independently developed and is highly different.

\section{annihilator of singularity category via finite birational extension}\label{sec:birat}

In this section, we relate $\ann_R \Dsg(R)$ to conductor ideal of module-finite birational extensions.

Throughout this section, $R$ is a commutative reduced noetherian ring, not necessarily local, and $K$ is its total quotient ring, and $\overline R$ is the integral closure of $R$ in $K$.

For a finitely generated $R$-module $M$, the stable endomorphism $\stEnd_R(M)$ is the quotient of $\End_R(M)$ by the maps factoring through finite projective $R$-modules.

\begin{chunk}For a finitely generated $R$-module $M$ and $u\in\End_R(M)$, write $M_K=M\otimes_R K$ and $u_K=u\otimes_R K$. Since $R$ is reduced, $K=\prod_{\mathfrak p\in\operatorname{Min}(R)}R_{\mathfrak p}$ is a finite product of fields. Define
\[
\Tr_K(u_K)=\big(\Tr_{R_{\mathfrak p}}(u_{\mathfrak p})\big)_{\mathfrak p\in\operatorname{Min}(R)}\in K,
\]
where each component is the ordinary matrix trace of an endomorphism of the finite-dimensional $R_\pp$-vector space $M_{\mathfrak p}$. If $M$ is finite free, $\Tr_K(u_K)=\Tr_R(u)\in R$, since localization preserves the matrix entries.

We distinguish this trace of an endomorphism from the trace ideal of $M$ defined as $\tr_R(M)=\sum_{f\in\Hom_R(M,R)}f(M)$ (\cite{zbMATH07140574,zbMATH07832887}).
\end{chunk}

\begin{proposition}\label{tr:main}
Let $I$ be an ideal of $R$ containing a nonzerodivisor of $R$, and set $B=(I:_K I)$. For every $n\geq1$ one has
\begin{align*}
\tr_R(I)\subseteq\ann_R\Ext_R^n(I,\Omega^n I)
\subseteq\ann_R\End_{\Dsg(R)}(Q_R I)\subseteq(R:_R B)
\end{align*}

\end{proposition}

\begin{proof} The first inclusion follows from \cite[Theorem 3.3]{Dey}. By \cite[Lemma 3.8(1)]{DLMO}, for every finitely generated $R$-module $M$, 
\begin{equation}\label{stable}
\ann_R\Ext_R^n(M,\Omega^n M)=\ann_R\stEnd_R(\Omega^{n-1}M).
\end{equation}
Put $\mathfrak a_n=\ann_R\Ext_R^n(I,\Omega^n I)$. By \cite[3.1 and Lemma 3.8(1)]{DLMO}, these ideals form an ascending chain, and by \cite[Proposition 4.2]{DLMO},
\begin{equation}\label{union}
\ann_R\End_{\Dsg(R)}(Q_R I)=\bigcup_{n\geq1}\mathfrak a_n.
\end{equation}

It remains to show that $\mathfrak a_n\subseteq(R:_K B)$. Take $a\in\mathfrak a_n$ and $b\in B$. Put $Z_i=\Omega^i I$ and choose exact sequences
\[
0\longrightarrow Z_{i+1}\longrightarrow F_i\xrightarrow{p_i}Z_i\longrightarrow0
\qquad(0\le i<n)
\]
with $F_i$ finite free. Let $u_0$ be multiplication by $b\in K$ on $I$, which induces an endomorphism on $I$ as $b\in (I:_K I)$. Inductively, starting with $i=0$, since $F_i$ is free, lift $u_i p_i$ along $p_i$ to $v_i\in\End_R(F_i)$ and put $u_{i+1}=v_i|_{Z_{i+1}}$. Set $\tau_i=\Tr_K((u_i)_K)$. As $I_K=K$, we have $\tau_0=b$. 

After tensoring with $K$, the above exact sequences split. With respect to the decomposition $(F_i)_K\cong (Z_{i+1})_K\oplus(Z_i)_K$, the map $(v_i)_K$ has block form
\[
\begin{pmatrix}(u_{i+1})_K&*\\0&(u_i)_K\end{pmatrix}.
\]
Taking traces componentwise gives
\[
\tau_{i+1}+\tau_i=\Tr_K((v_i)_K)=\Tr_R(v_i)\in R,
\]
where the last containment holds because $v_i$ is represented by a matrix over $R$ in a basis of $F_i$. Since $\tau_0=b$ and $\tau_{i+1}+\tau_i\in R$ for every $i$, induction yields
\[
\tau_{n-1}+(-1)^{n}b\in R.
\]

Since $a\in\ann_R\stEnd_R(Z_{n-1})$, multiplication by $a$ on $Z_{n-1}$ factors through a finite free $R$-module $G$ (see \cite[Lemma 3.1]{Dey}). Thus $au_{n-1}$ also factors through $G$, say $au_{n-1}=\beta\alpha$ with $\alpha:Z_{n-1}\to G$ and $\beta:G\to Z_{n-1}$. Using the identity $\Tr(AB)=\Tr(BA)$ for rectangular matrices of compatible sizes, componentwise over $K$, we obtain
\[
\begin{aligned}
a\tau_{n-1}&=\Tr_K(\beta_K\alpha_K)\\
&=\Tr_K(\alpha_K\beta_K)\\
&=\Tr_R(\alpha\beta)\in R,
\end{aligned}
\]
where the last inclusion is because since $\alpha\beta$ is an endomorphism of the finite free $R$-module $G$. Thus multiplying $\tau_{n-1}+(-1)^{n}b\in R$ by $a$ gives $ab\in R$. As $b\in B$ was arbitrary, we get $a\in(R:_R B)$ as desired.
\end{proof}

Now we can show that the annihilator in the singularity category of any module-finite birational extension is the conductor of that extension.  

\begin{corollary}\label{birational}
Let $R\subseteq S\subseteq K$ be a module-finite birational extension. Then, for every $n\geq1$,
\[
(R:_R S)=\ann_R \stEnd_R(\Omega^{n-1}_R S)=\ann_R\Ext_R^n(S,\Omega^n S)
=\ann_R\End_{\Dsg(R)}(S).
\]
\end{corollary}
\begin{proof}
Choose a nonzerodivisor $x\in R$ such that $I=xS\subseteq R$. Then $I^2=x^2S\cong S\cong I$, $(I:_K I)=S$ (\cite[Proposition 3.2]{zbMATH07832887}), and using \cite[Proposition 2.4]{zbMATH07140574} we get 
\[
\tr_R(I)=\tr_R(S)=S(R:_K S)=(R:_R S),
\]
where the last equality holds because  the conductor $(R:_ K S)=(R:_R S)$ is an ideal of $S$ (\cite[Exercise 2.11]{zbMATH05082631}). Applying \Cref{tr:main} and \cite[Lemma 3.8]{zbMATH07507853} we get the result.
\end{proof}

\begin{corollary}\label{cond}
One has
\[\ann_R\Dsg(R)\subseteq(R:_R\overline R).
\]

\end{corollary}
\begin{proof} For each $b\in\overline R$, the algebra $R[b]$ is a module-finite birational extension of $R$ inside $K$. Hence, by \Cref{birational},
\[
\ann_R\Dsg(R)\subseteq\ann_R\End_{\Dsg(R)}(R[b])=(R:_R R[b]).
\]
Taking the intersection over all $b\in\overline R$ gives
\[
\ann_R\Dsg(R)\subseteq\bigcap_{b\in\overline R}(R:_R R[b])=(R:_R \overline R).
\]
\end{proof}

\begin{corollary}\label{dim1main} Let $(R,\m)$ be a local ring of dimension $1$ whose $\m$-adic completion is reduced. Then, \[(R:_R \overline R)=\ca^2(R)=\ca(R)=\ann_R \Dsg(R)\] 
    
\end{corollary}

\begin{proof} Since $\widehat R$ is reduced hence so is $R$, and thus $R$ is Cohen--Macaulay as $\dim R=1$. Thus, $\Omega_R M$ is maximal Cohen--Macaulay for every finitely generated $R$-module $M$, hence \[(R:_R \overline R)\subseteq \ca^2(R)\] by \cite[Proposition 4.1]{Dey} (also see \cite[Proposition 3.1]{zbMATH00731838}). Also by definition and \cite[Proposition 5.3(1)]{Liu} we have \[\ca^2(R)\subseteq \ca(R)\subseteq \ann_R \Dsg(R)\]
    The conclusion now follows by \Cref{cond}. 
\end{proof}

\textbf{AI use disclosure:} AI models were used to proofread the manuscript.  

\bibliographystyle{amsplain}
\bibliography{singular_locus_and_annihilators_v2}

@article{BVdB,
  author        = {Bondal, Alexei I. and {Van den Bergh}, Michel},
  title         = {Generators and representability of functors in commutative and noncommutative geometry},
  journal       = {Mosc. Math. J.},
  year          = {2003},
  volume        = {3},
  number        = {1},
  pages         = {1--36},
  doi           = {10.17323/1609-4514-2003-3-1-1-36}
}

@misc{esentepe2025annihilationcohomologydimensionalgorenstein,
      title={Annihilation of cohomology over one dimensional almost Gorenstein rings, https://arxiv.org/abs/2510.05720}, 
      author={Özgür Esentepe},
      year={2025},
      eprint={2510.05720},
      archivePrefix={arXiv},
      primaryClass={math.AC},
      url={https://arxiv.org/abs/2510.05720}, 
}

@article{zbMATH00731838,
 author = {Wang, Hsin-Ju},
 title = {On the {Fitting} ideals in free resolutions},
 fjournal = {Michigan Mathematical Journal},
 journal = {Mich. Math. J.},
 issn = {0026-2285},
 volume = {41},
 number = {3},
 pages = {587--608},
 year = {1994},
 language = {English},
 doi = {10.1307/mmj/1029005082},
 zbMATH = {731838},
 Zbl = {0822.13007}
}

@book{zbMATH05082631,
 author = {Swanson, Irena and Huneke, Craig},
 title = {Integral closure of ideals, rings, and modules},
 fseries = {London Mathematical Society Lecture Note Series},
 series = {Lond. Math. Soc. Lect. Note Ser.},
 issn = {0076-0552},
 volume = {336},
 isbn = {0-521-68860-4},
 year = {2006},
 publisher = {Cambridge: Cambridge University Press},
 language = {English},
 zbMATH = {5082631},
 Zbl = {1117.13001}
}

@article{zbMATH07140574,
 author = {Kobayashi, Toshinori and Takahashi, Ryo},
 title = {Rings whose ideals are isomorphic to trace ideals},
 fjournal = {Mathematische Nachrichten},
 journal = {Math. Nachr.},
 issn = {0025-584X},
 volume = {292},
 number = {10},
 pages = {2252--2261},
 year = {2019},
 language = {English},
 doi = {10.1002/mana.201800309},
 zbMATH = {7140574},
 Zbl = {1427.13008}
}

@article{zbMATH07832887,
 author = {Dao, Hailong and Lindo, Haydee},
 title = {Stable trace ideals and applications},
 fjournal = {Collectanea Mathematica},
 journal = {Collect. Math.},
 issn = {0010-0757},
 volume = {75},
 number = {2},
 pages = {395--407},
 year = {2024},
 language = {English},
 doi = {10.1007/s13348-023-00391-y},
 zbMATH = {7832887},
 Zbl = {1548.13057}
}

@misc{Dey,
 author = {Souvik Dey},
 title = {Trace ideal and annihilator of {Ext} and {Tor} of regular fractional ideals, and some applications, https://arxiv.org/abs/2210.03891},
 year = {2022},
 howpublished = {Preprint, {arXiv}:2210.03891 [math.{AC}] (2022)},
 url = {https://arxiv.org/abs/2210.03891},
 arXiv = {arXiv:2210.03891}
}

@misc{mifune2026stronggenerationsubcategoriesmodule,
      title={Strong generation of subcategories in module and singularity categories over local rings, https://arxiv.org/abs/2612.27638}, 
      author={Yuki Mifune},
      year={2026},
      eprint={2612.27638},
      archivePrefix={arXiv},
      primaryClass={math.AC},
      url={https://arxiv.org/abs/2612.27638}, 
}

@article{DLT,
  author        = {Dey, Souvik and Lank, Pat and Takahashi, Ryo},
  title         = {Strong generation for module categories},
  journal       = {J. Pure Appl. Algebra},
  year          = {2025},
  volume        = {229},
  number        = {10},
  pages         = {108070},
  doi           = {10.1016/j.jpaa.2025.108070}
}

@book{zbMATH01194481,
 author = {Bruns, Winfried and Herzog, J{\"u}rgen},
 title = {{Cohen--Macaulay} rings},
 edition = {Revised},
 fseries = {Cambridge Studies in Advanced Mathematics},
 series = {Camb. Stud. Adv. Math.},
 volume = {39},
 isbn = {0-521-56674-6},
 year = {1998},
 publisher = {Cambridge University Press},
 address = {Cambridge},
 zbMATH = {1194481},
 Zbl = {0909.13005}
}

@book{zbMATH01544059,
 author = {Christensen, Lars Winther},
 title = {Gorenstein dimensions},
 fseries = {Lecture Notes in Mathematics},
 series = {Lect. Notes Math.},
 issn = {0075-8434},
 volume = {1747},
 isbn = {3-540-41132-1},
 year = {2000},
 publisher = {Springer-Verlag},
 address = {Berlin},
 doi = {10.1007/BFb0103980},
 zbMATH = {1544059},
 Zbl = {0965.13010}
}

@article{zbMATH07123134,
 author = {Esentepe, {\"O}zg{\"u}r},
 title = {The cohomology annihilator of a curve singularity},
 fjournal = {Journal of Algebra},
 journal = {J. Algebra},
 issn = {0021-8693},
 volume = {541},
 pages = {359--379},
 year = {2020},
 doi = {10.1016/j.jalgebra.2019.08.037},
 zbMATH = {7123134},
 Zbl = {1495.13025}
}

@article{DLMO,
  author        = {Dey, Souvik and Liu, Jian and Mifune, Yuki and Otake, Yuya},
  title         = {Generation of singularity categories and infinite injective dimension locus via annihilation of cohomologies},
  journal       = {Canad. J. Math.},
  year          = {2026},
  pages         = {1--36},
  doi           = {10.4153/S0008414X26102338},
  note          = {First View}
}

@article{IT,
  author        = {Iyengar, Srikanth B. and Takahashi, Ryo},
  title         = {Annihilation of cohomology and strong generation of module categories},
  journal       = {Int. Math. Res. Not. IMRN},
  year          = {2016},
  number        = {2},
  pages         = {499--535},
  doi           = {10.1093/imrn/rnv136}
}

@article{ITregular,
  author        = {Iyengar, Srikanth B. and Takahashi, Ryo},
  title         = {Openness of the regular locus and generators for module categories},
  journal       = {Acta Math. Vietnam.},
  year          = {2019},
  volume        = {44},
  number        = {1},
  pages         = {207--212},
  doi           = {10.1007/s40306-018-0294-8}
}

@article{KimuraCM,
  author        = {Kimura, Kaito},
  title         = {Compactness of the {Alexandrov} topology of maximal {Cohen--Macaulay} modules},
  journal       = {Comm. Algebra},
  year          = {2025},
  volume        = {53},
  number        = {8},
  pages         = {3536--3549},
  doi           = {10.1080/00927872.2025.2462278}
}

@article{Kimura,
  author        = {Kimura, Kaito},
  title         = {Stability of annihilators of cohomology and closed subsets defined by {Jacobian} ideals},
  journal       = {Q. J. Math.},
  year          = {2026},
  volume        = {77},
  number        = {3},
  pages         = {587--606},
  doi           = {10.1093/qmath/haag019}
}

@article{zbMATH06502816,
 author = {Dao, Hailong and Takahashi, Ryo},
 title = {The dimension of a subcategory of modules},
 fjournal = {Forum of Mathematics, Sigma},
 journal = {Forum Math. Sigma},
 issn = {2050-5094},
 volume = {3},
 pages = {e19},
 note = {31 pp.},
 year = {2015},
 doi = {10.1017/fms.2015.19},
 zbMATH = {6502816},
 Zbl = {1353.13011}
}

@article{zbMATH05796757,
 author = {Takahashi, Ryo},
 title = {Classifying thick subcategories of the stable category of {Cohen--Macaulay} modules},
 fjournal = {Advances in Mathematics},
 journal = {Adv. Math.},
 issn = {0001-8708},
 volume = {225},
 number = {4},
 pages = {2076--2116},
 year = {2010},
 doi = {10.1016/j.aim.2010.04.009},
 zbMATH = {5796757},
 Zbl = {1202.13009}
}

@article{zbMATH07507853,
 author = {Dey, Souvik and Takahashi, Ryo},
 title = {Comparisons between annihilators of {Tor} and {Ext}},
 fjournal = {Acta Mathematica Vietnamica},
 journal = {Acta Math. Vietnam.},
 issn = {0251-4184},
 volume = {47},
 number = {1},
 pages = {123--139},
 year = {2022},
 doi = {10.1007/s40306-021-00443-0},
 zbMATH = {7507853},
 Zbl = {1485.13032}
}

@article{Liu,
  author        = {Liu, Jian},
  title         = {Annihilators and dimensions of the singularity category},
  journal       = {Nagoya Math. J.},
  year          = {2023},
  volume        = {250},
  pages         = {533--548},
  doi           = {10.1017/nmj.2022.45}
}

@article{Rouquier,
  author        = {Rouquier, Rapha{\"e}l},
  title         = {Dimensions of triangulated categories},
  journal       = {J. K-Theory},
  year          = {2008},
  volume        = {1},
  number        = {2},
  pages         = {193--256},
  doi           = {10.1017/is008004024jkt010}
}

@misc{Stacks,
  author       = {{The Stacks Project Authors}},
  title        = {The {Stacks Project}},
  howpublished = {\href{https://stacks.math.columbia.edu}{stacks.math.columbia.edu}},
  url          = {https://stacks.math.columbia.edu},
  year         = {2026}
}

@article{Takahashi,
  author        = {Takahashi, Ryo},
  title         = {Reconstruction from {Koszul} homology and applications to module and derived categories},
  journal       = {Pacific J. Math.},
  volume        = {268},
  number        = {1},
  year          = {2014},
  pages         = {231--248},
  doi           = {10.2140/pjm.2014.268.231}
}

\end{document}